\documentclass[12pt]{amsart}  \usepackage{cite}
\usepackage{longtable}
\usepackage{setspace}  %use this package to set linespacing as desired
\usepackage{float}
\usepackage{xcolor}
\usepackage{amsmath,amssymb,graphicx}
\usepackage[capitalise]{cleveref} % cleveref needs be loaded between amsmath and amsthm before the definitions of the environments theorems, lemmas, etc
\usepackage{amsthm}
\usepackage{verbatim,enumerate}
\usepackage{color,soul}

\newtheorem{theorem}{Theorem}%[section]
\newtheorem{corollary}[theorem]{Corollary}
\newtheorem{lemma}[theorem]{Lemma}
\newtheorem{proposition}[theorem]{Proposition}

\crefname{conjecture}{Conjecture}{Conjectures}

\crefname{question}{Question}{Questions}

\theoremstyle{definition}

\theoremstyle{remark}

\usepackage{mathtools}

\usepackage{anysize}
\marginsize{3cm}{3cm}{3cm}{3cm}%\marginsize{left}{right}{top}{bottom}
\renewcommand{\baselinestretch}{1.2}
\renewcommand{\baselinestretch}{1.25}
\usepackage{graphicx,float,enumerate}
\usepackage[ruled,boxed,commentsnumbered,norelsize]{algorithm2e}
\usepackage{verbatim}
\usepackage{url}
\usepackage{epstopdf}
\usepackage[notref,notcite,final]{showkeys}
\def\h{{\frac12}}

\def\h{{\frac12}}
\def\r{{\mathbb{R}}}

\begin{document}

\title{The maximum number of edges of decomposable geometric graphs and polytopes}
\author{Jie Wang}
\author{David Yost}
\address{No current research affiliation}
\address{Centre for Smart Analytics, Federation University, Mt. Helen, Victoria 3350, Australia}
\email{\texttt{wangjiebulingbuling@foxmail.com}}
\email{\texttt{d.yost@federation.edu.au}}
\date{\today}

\begin{abstract}
  A {\bf geometric graph} is any graph whose vertices are in $\r^m$ and whose edges are line segments joining them without crossings. We present some results about polytopes whose proofs are almost completely graph theoretic. In particular, if a decomposable geometric graph has $n$ vertices, all with degree at least $d$ ($d \ge 2$), and no vertex is  colinear with two of its neighbours, then it has at most $$\binom{n-d}{2}+\binom{d+1}{2}$$
edges. This bound is sharp. In case $d\ge4$, there is a decomposable $d$-polytope with precisely this many edges.  

% We give sharp upper bounds on the number of edges which a decomposable graph orpolytope can have. 
\end{abstract}

\maketitle

%\section{Introduction}

A {\bf geometric graph} is any graph whose vertices are in $\r^m$ and whose edges are line segments joining them without crossings \cite{Kal82}. We will say a vertex is {\bf degenerate} if it is colinear with two of its neighbours, or if it has degree less than 2. Similarly, we say a geometric graph is {\bf degenerate} if it has a degenerate vertex. We are mostly interested here in non-degenerate geometric graphs.

A local similarity of a geometric graph is any mapping from its vertices into the ambient space which respects the direction of each edge (i.e. whenever $u,v$ are adjacent vertices then $f(u)-f(v)$ is a scalar multiple of $u-v$). A geometric graph is then called {\bf indecomposable} if every local similarity is either (the restriction of) a similarity or a constant function. Note that a  similarity is determined by its values at two vertices. Thus a geometric graph with only one or two vertices is automatically indecomposable.

%Call a vertex degenerate if it is colinear with two of its neighbours, or if it has degree less than 2. Call a geometric graph degenerate if it has a degenerate vertex. 
%To avoid degeneracy, we generally assume that no two edges are colinear.

%Kallay (1982) showed that decomposability of polytopes is naturally related (more detail) to decomposability of their underlying graphs. \red{state precisely}

For convex polytopes, Kallay \cite{Kal82} showed that a convex polytope is decomposable, in the sense of Minkowski addition, if and only if its underlying geometric graph is decomposable. This result is the origin of our interest in geometric graphs.

Intuitively speaking, a geometric graph with  many edges will have more restrictions on the ``movement" of the vertices, and so sufficiently many edges should force indecomposability. For example, a complete geometric graph is indecomposable, and removing one edge is not enough to break down its indecomposability.

Our aim is to quantify this by finding a sharp bound for the number of edges of a polytope (with given dimension and number of vertices) which will ensure indecomposability. It turns out that the corresponding question for graphs has the same bound. Presenting the result in terms of graphs provides a more transparent proof and highlights the graph theoretic nature of the problem. 

%\blue{;investigated the edge dependency of a graph, constructed several interesting indecomposable polytopes, and turned the decomposition space of a convex polytopes into the language of a vector space.}

For polytopes, this problem is well understood in dimension 3, but has not been previously examined in higher dimensions. It is well known that a 3-polytope with $n$ vertices has at most $3n-6$ edges. If such a polytope has at least $3n-8$ edges, it has at most two faces which are not triangles, and so must be indecomposable. This is due to Smilansky \cite[Theorem 6.11 (c)]{Smi87}; note also \cref{extension} below. Smilansky \cite[Theorem 6.11 (b)]{Smi87} showed that this bound is sharp by exhibiting decomposable 3-polytopes with $n$ vertices and $3n-9$ edges, for every $n\ge6$. 

There are a number of sufficient conditions for a polytope or graph to be indecomposable; we refer to Padrol and Poullot \cite{PadPol26} for the most general and an account of previous work. We will use only the following one, which is a special case of \cite[Proposition 1]{PrzYos16}. It is easy to prove but surprisingly powerful. 

%\blue{(This theorem doesn't seem to be cross-referenced later on, so I will just state it, rather than listing it as a theorem )}

\begin{lemma}\label{extension}
Suppose that the vertices of a non-degenerate geometric graph can be labelled as $v_1,v_2,v_3,\ldots$ so that $v_1,v_2$ are adjacent and that for each $i\ge3$, $v_i$ is adjacent to at least two its predecessors. Then the geometric graph is indecomposable.
\end{lemma}

\begin{proof}
   It is easy to show that if $G$ is an indecomposable geometric graph, $v$ is not in $G$ and if $v$ is adjacent to two vertices in $G$, then the union of $G$ and $v$ and these two edges is also an indecomposable graph, provided $v$ is non-degenerate. Repeated application of this fact leads to the conclusion.
\end{proof}

%\blue{One idea for proving indecomposability is to build up an indecomposable subgraph until it is big enough. One operation to build up an indecomposable subgraph is called  simple extension. Let $G$ be an indecomposable geometric graph, if $v$ is not in $G$, non-degenerate, and is adjacent to two vertices in $G$, then the union of $G$ and $v$ and these two edges is also an indecomposable graph. Here, such vertex $v$ is called a {\bf simple extension} \textcolor{purple}{(your 1991 paper or 2008 paper?)}. For polytopes, we can be certain that it is indecomposable if we can extend an indecomposable subgraph of its skeleton such that it touches every facet of the polytope \cite{PrzYos08}. }

%The essential idea for proving indecomposability is now to build up a sequence of indecomposable subgraphs until one is big enough. We call a graph obtained by such extensions an {\bf extension graph}. A polytope is indecomposable if its skeleton contains an extension graph which touches every facet \cite{PrzYos08}.

%\red{need to discuss sometime conditional decomposability, including for graphs} \blue{(this will probably coincide with Germain's paper about frameworks - so it would be just repeating some stuff. We didn't make contribution in this paper about conditional decomposability, so I'm not sure it's a good idea to not to mention this)}

%\section{Graphs}

%Later we also study the role that particular subgraphs play in determining (in)\nobreak\hspace{0pt}decomposability. 
%For example, 

\begin{lemma}\label{lem:section2}
 Let $G$ be a geometric graph with at least three vertices. If $G$ is disconnected, or can be disconnected by removing one vertex, then it is decomposable. In particular, if $G$ has a vertex with degree $0$ or $1$, then it is decomposable.  
\end{lemma}
\begin{proof}
    Let $v$ be a vertex whose removal disconnects $G$. (If $G$ is already disconnected, we can take $v$ to be any vertex.) The remaining vertices can be partitioned into two subsets $A$ and $B$ so that there are no edges between them. Without loss of generality, assume that $v$ has neighbours in $A$. Define $f$ by fixing $v$ and every  vertex in $B$, and sending every vertex in $A$ to $v$. Then $f$ is a local similarity but not the restriction of a similarity. 
\end{proof}

To fix ideas, let us look at some geometric graphs with a small number of vertices. Triangles are indecomposable; it is easy to check that a geometric graph with three vertices but two or fewer edges is decomposable. A geometric graph with four vertices and five or six edges is indecomposable by \cref{extension}. 
%A geometric graph with four vertices and four edges may be decomposable or indecomposable.  
A geometric graph with four vertices and four edges is indecomposable if and only if it is an affinely independent cycle; see for instance \cite[Proposition 2]{PrzYos08}. A geometric graph with four vertices and three or fewer edges is decomposable by \cref{lem:section2}.

A geometric graph with 5 vertices and 4 or fewer edges is decomposable. A geometric graph with 5 vertices and 5 edges is indecomposable if and only if it is a 4-dimensional 5 cycle. Geometric graphs with 5 vertices and 6 edges fall into several cases.
\begin{enumerate}[(i)]
    \item If there are two triangles with a common edge, then the only other vertex has degree 1, so the graph is decomposable.
    \item  If there are two triangles intersecting at a vertex (the butterfly graph, or bow-tie graph), then the graph is  decomposable.
    \item   If there is a unique triangle, then there is a 4-cycle intersecting the triangle at an edge (the house graph), and so $G$ is decomposable if and only if the 4-cycle is planar.
    \item  If there are no triangles, then  $G$ is $K_{2,3}$. In this case, it turns out that $G$ decomposable if and only if it is contained in  a plane. 
    
\end{enumerate}

Recall that $K_n$ denotes the complete graph with $n$ vertices, while $K_{m,n}$ is the complete bipartite graph with $m$ and $n$ vertices. Note that if a geometric graph is isomorphic to $K_{2,2}$ or $K_{2,3}$ and is not contained in any plane, then it is indecomposable - this follows easily from \cite[Proposition 2]{PrzYos08}. We also denote as usual by $G[S]$ the induced subgraph from a subset $S$ of vertices of $G$.

 Geometric graphs with 5 vertices and 7 or more edges are indecomposable. Geometric graphs with 6 vertices are more complicated.

%\section{Graphs with not many vertices}

The next lemma is essentially   \cite[Lemma 5]{Yos91}, whose simple proof we repeat here. 
It depended on the following concept: 
%whose application we now extend to polytopes and graphs with more vertices. 
call a subset $S$ with cardinality at least two of the set of vertices of a graph $G$ {\bf extendable}
if there is a vertex $v\notin S$ which is adjacent to at least two vertices in $S$; otherwise call it {\bf non-extendable}. Singleton sets are obviously non-extendable so we will ignore them.

\begin{lemma}\label{old}
 Let $G$ be a non-degenerate geometric graph with at most $2d$ vertices, all with degree at least $d$. Let $S$ be any subset of the vertices.
 \begin{enumerate}[(i)]
     \item  If $S$ is not extendable, then it has cardinality either $2$ or $d$, and $G$ has exactly $2d$ vertices. 
     \item If $G$ has strictly less than $2d$ vertices, then $G$ is indecomposable.
     \item In particular, any $d$-polytope with strictly less than $2d$ vertices is indecomposable.
 \end{enumerate}
 
\end{lemma}

\begin{proof}
 Every vertex of $G$ is adjacent to at least $d$ other vertices. 
 
    (i) Let $m = |S|$; first consider the case that $m> d$. Then every vertex outside $S$ is adjacent to at most $2d-m-2$ other vertices outside $S$, and hence to at least $d-(2d-m-2)\ge2$ vertices in $S$. Thus $S$ is extendable. 

    Now suppose $2\le m\le d$.
    Any vertex in $S$ is adjacent to at most $m-1$ other vertices in $S$, and so must be adjacent to at least $d-m+1$ vertices outside $S$. If $S$ were not extendable, then $G$ would have at least $m(d- m + 1) + m$ vertices. But $m(d- m + 1) + m \ge 2d$ with equality holding if and only if $m=2$ or $m=d$.
    
    (ii) Part (i) shows that any subset of vertices of $G$ with cardinality at least two is extendable, so $G$ is indecomposable by \cref{extension}.
    
    (iii) This follows immediately from (ii). 
\end{proof}

%The previous lemma is the case $k<0$ of the next result. In this paper we will deal with the case , $k\le3$ in more detail.

\begin{comment}

    Let $G$ be a graph with $2d+k$ vertices. If $k\le0$, assume that every vertex has degree at least $d$. If $k>0$, make the stronger assumption that $G$ is $d$-connected.
    \begin{enumerate}
        \item Every set of vertices with cardinality strictly greater than $d+k$ is extendable.
        \item If an inextendable set has cardinality $m\le d$, then $k\ge(d-m)(m-2)$.
    \end{enumerate}

\begin{proof}
    (i) Easy.

    (ii) Inextendability means that the sets of neighbours outside $S$ of different vertices in $S$ are disjoint. Each vertex in $S$ has at most $m-1$ neighbours in $S$ and hence at least $d-m+1$ neighbours outside $S$. considering the total number of vertices,
    $2d+k\ge m(d-m+1)+m$ whic his equivalnet to the stated inequality.
\end{proof}
\end{comment}

Part (ii) of the following proposition is not new but its proof is more graph theoretic than either \cite[Theorem 9]{PrzYos16} or \cite[Theorem 7.1, page 39]{Kal79}.

 \begin{proposition}\label{2d}
    Let $G$ be a non-degenerate geometric graph with $2d$ vertices, all with degree at least $d$. 
\begin{enumerate}[(i)]
    
    \item  If $G$ has no triangles, then $G$ is $K_{d,d}$. Otherwise $G$ is either indecomposable, or the graph of a simplicial prism.
    \item  Let $P$ be a $d$-polytope with $2d$ vertices. Then $P$ is either indecomposable or a simplicial prism (which is decomposable).
\end{enumerate}
\end{proposition}

\begin{proof}
    (i) If $G$ has no triangles, the set of neighbours of any vertex must have cardinality $d$ and have no edges. If $G$ contains a triangle and is decomposable, it must have a non-extendable set $S$ of vertices with cardinality $d$. The complementary set $T$ has cardinality $d$ and each $t\in T$ can have at most one neighbour in $S$ and vice versa. The degree requirements then forces $S, T$ to be complete. So the graph of $G$ is the graph of a simplicial prism if it is decomposable.
    
    (ii) follows from (i).
\end{proof}

It is possible to give similar results for graphs with $2d+1$ vertices 
but here we need to assume $d$-connected. Consider two $d$-simplices whose intersection is a single vertex (of both). This graph has $2d+1$ vertices, every vertex has degree at least $d$, but it is decomposable.

%\section{Main results}
Finally we present  our main result.

%It seems that \cref{thm:polytope_vlargedegree} is rather a graph theory result for our main concern. Sothe following, which turns out to give us an induction base for.

\begin{theorem}\label{thm:main}
    Let $G$ be a non-degenerate geometric graph with $n$ vertices, all with  degree at least $d$. Suppose the number of edges in $G$ is at least $\binom{n-d}{2}+\binom{d+1}{2}+1$. Then $G$ is indecomposable.
\end{theorem}
\begin{proof}
   From the identity
   $$ \binom{n-d}{2}+\binom{d+1}{2} = \binom{n}{2}-d(n-d-1),$$
   we see that the assertion is equivalent to the statement that if $G$ has strictly less than $d(n-d-1)$ missing edges, then it is indecomposable. We will prove this assertion by induction on $n$.

   The assertion is vacuous if $n=1$ or 2. If $n=3$, the hypothesis is that $G$ has no missing edges, and then the conclusion is clear.

   Now let $n\ge4$. If $n<2d+1$, indecomposability follows from \cref{old} and \cref{2d}. Henceforth we may assume that $d\le\h(n-1)$. Denote by $d'$ the minimum degree of all vertices. For the same reason, we may suppose $d'\le\h(n-1)$. Since $d'\ge d$, we have $d(n-d-1)\le d'(n-d'-1)$.

   Let $v$ be a vertex with degree $d'$ and $G'$ the graph resulting from the removal of $v$. Then $G'$ has $n-1$ vertices, all with degree at least $d'-1$. Every missing edge of $G$ is either a missing edge of $G'$ or contains $v$. Thus the number of missing edges of $G'$ is
   $$<d'(n-d'-1)-(n-d'-1)=(d'-1)((n-1)-(d'-1)-1).$$

   Before applying induction, we need to verify that $G'$ is non-degenerate. The collinearity requirement is obviously satisfied, so we just need to check that each vertex of $G'$ has degree at least 2. This is clear if $d'\ge3$. If $d'=2$, then the number of missing edges in $G'$ is $<n-3$. Thus every vertex in $G'$ has degree at least 2.

   By induction, $G'$ is indecomposable. Being a simple extension, so is $G$.
\end{proof}

This bound is optimal. If we glue a simplicial prism onto a simplex face of a neighborly $d$-polytope with $n-d$ vertices we obtain a decomposable $d$-polytope with $\binom{n-d}{2}+\binom{d+1}{2}$ edges. This construction works for $d\ge4$ and any $n>2d$; for $d=3$ it works for $n=7$. We now show that decomposable graphs with the maximal number of edges have a similar structure.

%The equality case essentially follows from the proof of the main theorem. We present it here for the sake of completeness.

\begin{corollary}
    Let $G$ be a non-degenerate geometric graph with $n$ vertices, all with degree at least $d$. Suppose the number of edges in $G$ is exactly $\binom{n-d}{2}+\binom{d+1}{2}$ and that $G$ is decomposable. Then it is either 
    \begin{enumerate}[(i)]
        \item the union of a $K_{n-d}$ and a $K_d$ where for each vertex in that $K_d$, there is a unique and distinct  neighbour in $K_{n-d}$, or
        \item the union of a $K_{n-d}$ and a $K_d$ where for each vertex in that $K_d$, there is a unique vertex in  $K_{n-d}$ which is a neighbour of every vertex in $K_{d}$.
     \item a planar realisation of $K_{2,3}$.
     %or $K_{\frac{n+1}{2},\frac{n-1}{2}}$ (depending on the parity of $n$). 
    \end{enumerate}
    
    \begin{proof}
    We proceed by induction on $n$. From \cref{old}, we have $n\ge2d$, so the cases $n=1,2,3$ are not applicable. When $n=4$, we have $d=2$, it is a planar quadrilateral. When $n=5$, it is either the butterfly graph, the house  graph or a planar $K_{2,3}$.

    %If $n=6$, then $d=2$ or 3. In either case, $G$ has 9 edges. If $G$ had a vertex with degree 2, its removal would leave a graph $G'$ with 5 vertices and 7 edges, which would be indecomposable by ... Being a simple extension, $G$ would also be indecomposable, contrary to hypothesis. So every vertex has degree at least 3, hence exactly 3 since $G$ has only 9 edges. There are only two such graphs, the triangular prism (which fits the conclusion) and $K_{3,3}$ (which is indecomposable by ....).

    Assume now that $n\ge6$ and that the statement is true for $n-1$. Again, let $d'$ be the minimum degree of $G$. Let $v$ be a vertex with degree $d'$ and $G'$ the graph resulting from the removal of $v$. Then $G'$ has $n-1$ vertices, all with degree at least $d'-1$. The number of missing edges in 
    $G'$ is 
    $$d(n-d-1)-(n-1-d') \le d'(n-d'-1)-(n-1-d')=(d'-1)((n-1)-(d'-1)-1).$$ 
    We first rule out the case that $G'=K_{2,3}$. If it were, we would have $n=6$, $G$ would have 9 edges and $d=d'=3$. Then the vertex in $G\setminus G'$ would be adjacent to all 3 vertices in $G'$ with degree 2, forcing $G$ to be $K_{3,3}$. If a $K_{3,3}$ is not contained in a plane, then it contains an affinely independent 4-cycle, and hence is indecomposable, contrary to hypothesis. On the other hand, if  $K_{3,3}$ is contained in a plane, then its edges must cross somewhere, which is ruled out by our initial assumption of being a geometric graph.

    Suppose $G'$ is non-degenerate, then by \cref{thm:main}, if the number of missing edges in $G'$ is strictly less than $(d'-1)((n-1)-(d'-1)-1)$, then $G'$ is indecomposable and $G$ would be indecomposable by extension. By \cref{old} and \cref{2d}, we may assume $d\le d' \le \h(n-1)$, we have $d=d'$. By induction, $G'$ satisfies the conclusion; $G'$ is the union of a $K_{n-d}$ and a $K_{d-1}$, where for each vertex in that $K_{d-1}$, 
    there is a unique neighbour in $K_{n-d}$. By minimum degree, the vertices in $K_{d-1}$ are all adjacent to the vertex $v$ and the vertex $v$ has one neighbour in $K_{n-d}$.

    We also need to show that $G$ falls either into case (i) or case (ii), i.e. that the neighbors in $K_{n-d}$  of the vertices in $K_d$ are either all the same or all different. Suppose not, i.e. that there are distinct vertices $u_1,u_2,u_3\in K_d$ and $w_1,w_2\in K_{n-d}$ such that  $u_1$ is adjacent to $w_1$ and that $u_2,u_3$ are both adjacent to $w_2$. So $G[K_d \cup w_2]$ is indecomposable. Since $w_1$ has two neighbours in $G[K_d \cup w_2]$, by \cref{extension}, $G[K_d \cup w_2 \cup w_1]$ is indecomposable. Since $G[K_d \cup w_2 \cup w_1]$ and the $K_{n-d}$ share a common edge, the graph $G$ would be indecomposable, contrary to our assumption.    
    
%    According to \cite[Theorem 2]{PrzYos16}, replacing any edge of an indecomposable geometric graph by another indecomposable geometric graph leaves with an indecomposable geometric graph. Now consider the triangle with vertices $u_1,w_1,w_2$, which is indecomposable. The edge $u_1w_2$ does not belong to $G$; we replace it by the indecomposable graph $K_d\cup\{w_2\}$. Then replace the edge $w_1w_2$  by $K_{n-d}$. The result is an indecomposable geometric graph containing every vertex of $G$. This means that $G$ is indecomposable, contrary to hypothesis.

    Suppose $G'$ is degenerate, i.e. the minimum degree of $G'$ is 1, so $d'=d=2$. Denote by $v'$ a vertex with degree 1 in $G'$. It follows that $v$ is adjacent to $v'$. Since $v$ and $v'$ have degree exactly 2 in $G$, the number of edges in $G'\setminus v'$ is exactly $\binom{n-2}{2}$. Hence $G'\setminus v'$ is a $K_{n-2}$, and the result follows.

%    \red{Finally, consider the case when $G'$ is $K_{m_1,m_2}$ where $m_1+m_2=n-1$ and $|m_1-m_2\le1$.}
    \end{proof}
\end{corollary}

%This bound is best possible for $d\ge4$. 

%For $d$-dimensional polytopes with $d\ge 4$, this is achievable by a graph-connected sum of a simplicial prism and a neighbourly polytope with $n-d$ vertices. For $d=3$, refer to \cite{Smi87}. 

Finally, we note that under a stronger connectedness assumption, the existence of a single vertex with sufficiently high degree ensures indecomposability.

\begin{theorem}\label{thm:polytope_vlargedegree}
    Suppose a $d$-connected non-degenerate geometric graph $G$ has a vertex with $\le d-2$ non-neighbours or equivalently a vertex with degree at least $f_0(G)-d+1$. Then $G$ is indecomposable.

    \begin{proof}
        Call the vertex $v$. Removing $v$ and all of its non-neighbours leaves us with a graph which must be connected. Hence there is a path $v_1,v_2,v_3,\ldots$ of successively pairwise adjacent vertices which contains all and only the neighbours of $v$; there may be some repetition in this list.

        Reattaching $v$ gives us a graph $G'$ which contains a chain of triangles, with each successive pair having a common edge. Thus $G'$ is indecomposable. Since there are at most $d-2$ vertices lying outside $G'$, every such vertex outside $G'$ has at least two neighbours in $G'$. Thus $G'$ is extendable and $G$ is indecomposable.
    \end{proof}
\end{theorem}

In particular,  a $d$-poytope with $n$
 vertices, one of which has degree at least $n-d+1$, is indecomposable.

{\bf Acknowledgements.} The second author's contribution was supported in part by the Alexander von Humboldt Foundation.


\begin{thebibliography}{99}

\bibitem{Gru03} Gr{\"u}nbaum, B.:
{\it Convex polytopes.
Second edition}, Graduate Texts in Mathematics, vol. {\bf221}. Springer-Verlag, New York, 2003.

\bibitem{Kal79}
Kallay, M.: {\it Decomposability of Convex Polytopes} (in Hebrew), Ph.D. Dissertation, The
Hebrew University of Jerusalem, 1979.


\bibitem{Kal82}
Kallay, M.:
Indecomposable Polytopes,
{\it Israel J. Math.} {\bf 41} (1982), 235--243.

\bibitem{PadPol25}
Padrol, A.; Poullot, G. New criteria for polytope indecomposability and new rays of the submodular cone.
{\it S{\'e}minaire Lotharingien de Combinatoire \bf93B} (2025) Article no. 155, 12 pp. Proceedings of the 37th Conference on Formal Power Series and Algebraic Combinatorics (Sapporo).


\bibitem{PadPol26}
Padrol, A.; Poullot, G. The graph of implicit edge dependencies for indecomposability and beyond, arXiv:2512.05307v5.

\bibitem{Pin21}
Pineda-Villavicencio, G.
A new proof of Balinski's theorem on the connectivity of polytopes,
{\it Discrete Math. \bf344} (2021), no. 7, Paper No. 112408, 3 pp.
%arXiv:2009.04658



\bibitem{PinBook}
Pineda-Villavicencio, G., {\it Polytopes and graphs.} Cambridge University Press, 2025.

\bibitem{PinUgoYosEXC}
Pineda-Villavicencio, G., Ugon, J., Yost, D.:
The excess degree of a polytope.
{\it SIAM J Discrete M. \bf32}, no. 3 (2018), 2011--2046.

\bibitem{PinUgoYosLBT}
Pineda-Villavicencio, G., Ugon, J., Yost, D.:
Lower bound theorems for general polytopes, {\it European J. Combin. \bf79} (2019), 27--45.



\bibitem{PinUgoYos2d+2}
Pineda-Villavicencio, G., Yost, D.:
Minimum number of edges of polytopes with 
with $2d+2$ vertices, {\it Electron. J. Combin.} {\bf 29} (2022), no. 3, Paper No. 3.18, 19 pp.
 
\bibitem{PinYos22}
Pineda-Villavicencio, G., Yost, D.:
A lower bound theorem for $d$-polytopes with $2d+1$ vertices, {\it SIAM J Discrete Math.}  {\bf 36} (2022), no. 4, 2453--2974.


\bibitem{PrzYos08}
Przes{\l}awski, K., Yost, D.:
Decomposability of Polytopes.
{\it Discrete Comput. Geom. \bf 39}  (2008), 460--468.

\bibitem{PrzYos16}
Przes{\l}awski, K., Yost, D.:
More indecomposable polytopes.
{\it Extracta Math. \bf 31}  (2016), 169--188.


\bibitem{Smi87} Smilansky, Z.: Decomposability of polytopes and polyhedra. {\it Geom. Dedicata \bf24}  (1987), 29--49.

\bibitem{WanYos26}
  Wang, J.; Yost, D. (2026), Lower bound results for Conditionally decomposable polytopes, {\it Adv. Geom. \bf 26} (2026), {249-261}.
  %, https://doi.org/10.1515/advgeom-2026-0006,

\bibitem{Yos91}
 Yost, D.:
Irreducible convex sets,  {\it Mathematika}  {\bf38}
(1991), 134-155.
%, DOI: 10.1112/S0025579300006501, 


\bibitem{Zie95}
Ziegler, G.M.:
{\it Lectures on Polytopes}. Graduate Texts in Mathematics, vol. {\bf152}, Springer (New York, 1995).



    
\end{thebibliography}
\end{document}